\documentclass[11pt,a4paper,reqno]{amsart}
\usepackage[T1]{fontenc}
\usepackage[utf8]{inputenc}
\usepackage{lmodern,microtype}
\usepackage{amsmath,amssymb,amsthm,mathtools,mathrsfs}
\usepackage[margin=30mm,headheight=15pt]{geometry}
\usepackage[colorlinks=true,linkcolor=blue!45!black,citecolor=blue!45!black,urlcolor=blue!45!black]{hyperref}
\usepackage{xcolor}
\numberwithin{equation}{section}
\newtheorem{theorem}{Theorem}[section]
\newtheorem{proposition}[theorem]{Proposition}
\newtheorem{lemma}[theorem]{Lemma}
\newtheorem{corollary}[theorem]{Corollary}
\theoremstyle{remark}
\newtheorem{remark}[theorem]{Remark}
\newtheorem{example}[theorem]{Example}
\newcommand{\R}{\mathbb R}
\newcommand{\dd}{\,\mathrm d}
\newcommand{\eps}{\varepsilon}
\newcommand{\osc}{\operatorname{osc}}
\newcommand{\esssup}{\operatorname*{ess\,sup}}
\newcommand{\essinf}{\operatorname*{ess\,inf}}

\title[$\mathcal{C}^1$ regularity for planar orthotropic equations]{$\mathcal{C}^1$ regularity for solutions of planar generalized orthotropic equations}

\subjclass[2020]{35B65, 35J70, 49N60}
\keywords{Orthotropic equations, gradient continuity, convex integrands, singular measures, planar regularity}

\author[B. Lledos]{Benjamin Lledos}
\address[B. Lledos]{N\^\i mes Université, Laboratoire MIPA, Site des Carmes, Place Gabriel P\'eri, 30021 N\^\i mes, France.}
\email{benjamin.lledos@unimes.fr}

\begin{document}

\begin{abstract}
    In this paper, we establish \(\mathcal{C}^1\) regularity for locally Lipschitz solutions of a general two-dimensional orthotropic equation involving two strictly convex functions \(F\) and \(G\). In addition to strict convexity of $F$ and $G$, we solely require a positive density on their second derivatives with respect to the Lebesgue measure. We prove this result using a regularization method, Sobolev estimates, a specific transformation and a maximum principle.
\end{abstract}
\maketitle

\section{Introduction}
\subsection{A first example} In \cite{BB}, Bousquet and Brasco study local weak solutions of the following \emph{orthotropic p-Laplace equation}:
\[
\partial_1(|\partial_1u|^{p-2}\partial_1u)+\partial_2(|\partial_2u|^{p-2}\partial_2u)=0\,,
\]
where $\Omega\subset\R^2$, $p>1$ and $u\in W^{1,p}_{\rm loc}(\Omega)$ is a weak solution. Being a weak solution means
\[
\int_\Omega \big( |\partial_1u|^{p-2}\partial_1u \partial_1\varphi+|\partial_2u|^{p-2}\partial_2u \partial_2\varphi \big)\dd x =0
\]
for every $\Omega'\Subset\Omega$ and every $\varphi\in W^{1,p}_0(\Omega')$. In fact, another equivalent formulation is the following. A map $u\in W^{1,p}_{\rm loc}(\Omega)$ is a local weak solution if and only if it is a local minimizer of:
\[
\mathcal{F}:v\mapsto \int_{\Omega'} \big(\frac{1}{p}|\partial_1v|^{p}+\frac{1}{p}|\partial_2v|^{p} \big)\dd x\,,\quad v\in W^{1,p}_{\rm loc}(\Omega)\,, \Omega'\Subset\Omega\,.
\]

The main result in \cite{BB} is that every local minimizer of $\mathcal{F}$ is a $\mathcal{C}^1$ function. The aim of the paper is to investigate the $\mathcal{C}^1$ regularity of locally Lipschitz solutions.

\subsection{Main result}

Let $\Omega\subset\R^2$ be an open bounded set. We consider $F,G\in \mathcal{C}^1(\R)$ two strictly convex maps. We want to study locally Lipschitz solutions of :
\begin{equation}\label{eq:main}
    \partial_1 (F'(\partial_1 u))+ \partial_2 (G'(\partial_2 u)) = 0 \text{ in }\Omega\,.
\end{equation}
This equation is intended in the sense of distributions : 
$u\in W^{1,\infty}_{\mathrm{loc}}(\Omega)$ and, for every $\varphi\in C_c^\infty(\Omega;\R)$,
\begin{equation}\label{eq:weak}
\int_\Omega\bigl(F'(\partial_1u)\partial_1\varphi+G'(\partial_2u)\partial_2\varphi\bigr)\dd x=0\,.
\end{equation}

% If $F$ grows like a $p_1-$power type function and $G$ like a $p_2-$power type function, we can also consider the local minimzers of 
% \[
% \mathcal{F}_{p_1,p_2}(u,\Omega')=\int_{\Omega'} \big(F(\partial_1u)+G(\partial_2u)\big)\dd x\,.
% \]

    We do not assume that \(F,G\in C^2(\mathbb R)\). Since \(F\) and \(G\) are strictly convex and continuously differentiable, their derivatives are strictly increasing. Consequently, their distributional derivatives are nonnegative, locally finite Radon measures. Their Lebesgue decompositions are the following : 
    \begin{equation*}
        DF'= w_F(t)dt + d\mu^s_F \quad \text{and } \quad DG'= w_G(t)dt + d\mu^s_G
    \end{equation*}
    with $w_F,w_G\in L^1_{\mathrm{loc}}(\R)$ and nonnegative, and
$\mu_F^s,\mu_G^s$ are singular with respect to one-dimensional Lebesgue measure.
Our assumption is the following :
\begin{equation}\label{Hyp}\tag{Hyp}
    \int_\alpha^\beta w_F(t)\dd t>0,
\qquad \int_\alpha^\beta w_G(t)\dd t>0
\qquad \text{for all }-\infty<\alpha<\beta<\infty.
\end{equation}

We can state the main result of the paper.

\begin{theorem}\label{thm:main}
Suppose $F,G\in \mathcal{C}^1(\R)$ are strictly convex and satisfy \eqref{Hyp}. Every $u\in W^{1,\infty}_{\mathrm{loc}}(\Omega)$ satisfying \eqref{eq:main} belongs to $\mathcal{C}^1_{\mathrm{loc}}(\Omega)$.
\end{theorem}

\begin{remark}
    The existence of  locally Lipschitz solutions to \eqref{eq:main} has been well studied in the power-growth setting \cite{BBsup,BBLV,BBL}. We can also apply classical regularity theory if $F$ and $G$ have a quadratic growth at $\infty$. 
    
    If we are considering the associated minimization problem with Dirichlet boundary condition $\phi$, then, we can use the bounded slope condition. Namely, if $F$ and $G$ have at least linear growth, $\Omega$ is convex and $\phi$ defined over $\partial\Omega$ is the restriction of both a convex map and a concave one, then
 by \cite[Theorem 1.3]{BL}, we obtain the existence of globally Lipschitz minimizers.
\end{remark}

We can compute a modulus of continuity for the gradient of the solution $u$ depending on $\omega_{F,M}$ and $\omega_{G,M}$ two moduli of continuity linked to  $F$ and $G$ respectively.

\begin{corollary}\label{coro:modintro}
Let $x_0\in\Omega$,  $R>0$ and $M>0$ such that $B_{2R}(x_0)\Subset\Omega$ and 
$M\ge\|\nabla u\|_{L^\infty(B_{2R}(x_0))}$. We set
\begin{equation*}
 \mathcal E_R=\frac1{R^2}\int_{B_{2R}(x_0)}
 \bigl((\partial_1u)^2+(\partial_2u)^2+|F'(\partial_1u)|^2+|G'(\partial_2u)|^2\bigr)\dd x.
\end{equation*}
If $u$ is a locally Lipschitz solution of \eqref{eq:main} , for every $0<\rho<R$,
\begin{equation*}
 \osc_{B_\rho(x_0)}\nabla u
 \le\omega_{F,M}\!\left(\frac{C\mathcal E_R^{1/2}}{\sqrt{\log(R/\rho)}}\right)
 +\omega_{G,M}\!\left(\frac{C\mathcal E_R^{1/2}}{\sqrt{\log(R/\rho)}}\right)\,.
\end{equation*}
Here, $C$ is a numerical constant, in fact $C=96$ works.
\end{corollary}

The following result is a direct corollary Theorem \ref{thm:main}.
\begin{corollary}\label{coro:1}
    If $F,G\in \mathcal{C}^1(\R)$ are strictly convex  and $F',G'\in W^{1,1}_{\mathrm{loc}}(\R)$, then every locally Lipschitz weak solution of \eqref{eq:main} belongs to $\mathcal{C}^1_{\mathrm{loc}}(\Omega)$.
\end{corollary}

This result can even be generalized.

\begin{corollary}\label{coro:app}
    If $F,G\in \mathcal{C}^1(\R)$ are strictly convex and for every interval $I\subset\R$ there exist $I_F$ and $I_G$ two nonempty open subintervals such that
    \[ \mu_F^s(I_F)=\mu_G^s(I_G)=0\,,\]
    then every locally Lipschitz weak solution of \eqref{eq:main} belongs to $\mathcal{C}^1_{\mathrm{loc}}(\Omega)$.
\end{corollary}

\subsection{Ideas of the proofs}
The proof consists of four main steps. First, we approximate \(F\) and \(G\) by sequences of smooth, uniformly convex functions with quadratic growth at infinity $(F_n)_{n\in\mathbb{N}}$ and $(G_n)_{n\in\mathbb{N}}$. Therefore, we obtain smooth minimization problems with a unique smooth solution $(u_n)_{n\in\mathbb{N}}$. The goal is to prove a uniform modulus of continuity for the gradient of $u_n$, and be able to pass to the limit to obtain a $\mathcal{C}^1$ estimate for the original solution $u$.

The second step is to use the absolutely continuous parts of $DF'$ and $DG'$ thanks to \eqref{Hyp}. For every $s\in\R$, we set
\begin{equation*}
 T_F(s)=\int_0^s\frac{w_F(t)}{1+w_F(t)}\dd t\,,
 \qquad T_G(s)=\int_0^s\frac{w_G(t)}{1+w_G(t)}\dd t\,.
\end{equation*}
Actually, we use the same transformations but for the smooth problems: 
\begin{equation*}
 T_{F,n}(s)=\int_0^s\frac{a_n'(t)}{1+a_n'(t)}\dd t,
 \qquad
 T_{G,n}(s)=\int_0^s\frac{b_n'(t)}{1+b_n'(t)}\dd t\,.
\end{equation*}
We apply these transformations to the corresponding partial derivatives of the solutions. We obtain  a uniform $W^{1,2}$ estimate after regularization, even when $a'$ or $b'$ tends to zero or infinity in Lemma \ref{lem:transbound}: 
\begin{lemma}
Let
\[
 f_n=T_{F,n}(\partial_1u_n),\qquad g_n=T_{G,n}(\partial_2u_n).
\]
For every $r<R$ the sequences $(f_n)$ and $(g_n)$ are uniformly bounded in $W^{1,2}(B_r)$.
Moreover,
\begin{equation*}
 f_n\rightarrow T_F(\partial_1u),\qquad
 g_n\rightarrow T_G(\partial_2u)
 \quad\text{strongly in }L^2(B_R).
\end{equation*}
\end{lemma}

Then, we use the maximum principle for smooth uniformly elliptic equations and a planar logarithmic oscillation lemma to obtain the desired modulus of continuity.

\begin{lemma}
Let $U\subset\R^2$ be open and $f\in W^{1,2}_{\mathrm{loc}}(U)$. Assume that for every disk $D\Subset U$ the weak maximum and minimum principles hold in the form
\begin{equation*}
 \esssup_D f\le \esssup_{\partial D}f,
 \qquad
 \essinf_D f\ge \essinf_{\partial D}f,
\end{equation*}
whenever the Sobolev trace on the circle has its one-dimensional representative. Then $f$ has a continuous representative, and for concentric disks
$B_\rho(x_0)\subset B_R(x_0)\Subset U$,
\begin{equation*}
 \bigl(\osc_{B_\rho(x_0)} f\bigr)^2
 \le\frac{2\pi}{\log(R/\rho)}
 \int_{B_R(x_0)}|\nabla f|^2\dd x\,,
\end{equation*}
where  $\osc_E f=\sup_E f-\inf_E f$.
\end{lemma}

Finally, we prove some convergence results and use the fact that the transformations are invertible to obtain the $\mathcal{C}^1$ regularity :
\begin{proposition}
On every compact subset $K\Subset B_R$, the families $(f_n)_{n\in\mathbb{N}}$ and $(g_n)_{n\in\mathbb{N}}$ are equicontinuous. Moreover, their locally uniform  limits, up to a subsequence, agree almost everywhere with $T_F(p)$ and $T_G(q)$, respectively.
\end{proposition}

\subsection{Link with the existing literature} The question of $\mathcal{C}^1$ regularity and the orthotropic problems have been extensively studied in the Calculus of Variations.

\subsubsection{Orthotropic power growth and Lipschitz estimates}
We begin with the literature linked to the minimization of the orthotropic power growth functional :

\[
u\mapsto\int_\Omega \big(\frac{1}{p_1}|\partial_1u|^{p_1}+\frac{1}{p_2}|\partial_2u|^{p_2} \big)\dd x\,,
\]
with $1<p_1,p_2$.
As stated at the beginning of the introduction, Bousquet and Brasco \cite{BB} established $\mathcal{C}^1$ regularity for planar orthotropic $p$-harmonic equations for $1<p$. Ricciotti \cite{Ricciotti} treats the singular range $1<p<2$ and gives a modulus of continuity. In \cite{Bousquet}, Bousquet proves the $\mathcal{C}^1$ regularity of the Lipschitz solutions with distinct directional power exponents. These papers cover the power-law examples of our theorem. The study of the Lipschitz regularity of the solutions is also a dynamic topic.
Bousquet, Brasco, Leone and Verde \cite{BBLV} obtained Lipschitz regularity for orthotropic $p$-harmonic functions with $p\ge2$, while Bousquet--Brasco \cite{BBsup} and Bousquet--Brasco--Leone \cite{BBL} proved local Lipschitz estimates for model nonstandard-growth orthotropic energies, in superquadratic and subquadratic regimes respectively. These are important ways of verifying a Lipschitz hypothesis for particular classes. Finally, 
Qianyun and Xinyan prove in a recent preprint \cite{QX} the $\mathcal{C}^{1,\alpha}$ regularity for the solutions of the  planar orthotropic $p$-harmonic equation for $p>1$, and Katgi proved in \cite{YK}  the $\mathcal{C}^{1,\frac{1}{p-1}}$ regularity for the solutions of the  planar orthotropic $p$-harmonic equation for $p>2$, with optimality of the exponent.

\subsubsection{Degenerate and singular ellipticity in the plane}
Our problem can be linked to the study of the following equation:
\begin{equation}\label{eq:general-field}
 \operatorname{div}\mathcal{G}(\nabla u)=0,\qquad \mathcal{G}:\R^2\rightarrow\R^2\,,
\end{equation}
where the orthotropic field is $\mathcal{G}(s,t)=(a(s),b(t))$. Strict convexity of $F$ and $G$ implies
\[
 (\mathcal{G}(\xi)-\mathcal{G}(\zeta))\cdot(\xi-\zeta)>0\qquad(\xi\ne\zeta)\,.
\]
If $\mathcal{G}$ is the gradient of a convex function, this equation can be seen as the Euler-Lagrange equation of a minimization problem.
De~Silva and Savin \cite{DeSilvaSavin} proved $\mathcal{C}^1$ regularity results for Lipschitz minimizers of planar convex energies under geometric restrictions on the sets where the Hessian loses ellipticity from below or becomes unbounded. Lacombe and Lamy \cite{LL}  relaxed this geometry: for strictly convex $\mathcal{C}^1$ potentials their \cite[Theorem~1.1]{LL} assumes that, in the relevant compact gradient range, the \emph{simultaneous} degeneracy/singularity set is finite. Lamy and Tione \cite{LT} develop a broader theory under mere strict monotonicity, including a pointwise gradient localization theorem and the fact that the set of nondifferentiability points of a Lipschitz solution is $\mathcal H^1$-negligible (\cite[Theorem~1.1]{LT}). They obtain full $\mathcal{C}^1$ regularity under additional geometric hypotheses on the degeneracy set, including certain unions of boundaries of strictly convex sets, which can be used for instance in radial problems.

\subsubsection{Stress continuity}
We can find in \cite{Lledos} different statements on the  continuity of the stress $\mathcal{G}(\nabla u)$ from Equation \eqref{eq:general-field} for classes of planar degenerate or singular equations under assumptions on the locally Lipschitz field $\mathcal{G}$. 
In our present strictly monotone setting, continuity of $\mathcal{G}(\nabla u)$ would in fact imply continuity of $\nabla u$. However, in our setting, $\mathcal{G}(s,t)=(a(s),b(t))$ where $a$ and $b$ may fail to be locally Lipschitz. We rely on the transformations $T_F$ and $T_G$ and use a similar strategy to \cite{Lledos}. We obtain Sobolev bounds for scalar monotone transformations instead of a Sobolev estimate for the full stress gradient.

\subsection{Plan of the paper} The paper is organized as follows.
We start with Section $2$ detailing some examples where we can apply Theorem \ref{thm:main}. The beginning of Section $3$ is dedicated to the computation of $2\times2$ determinants and the approximation of our problem. We introduce the new transformations at the end of this section. Section $4$ is devoted to the uniform Sobolev estimates, continuity estimates and convergence from smooth problems to the original one. We prove the main results in Section $5$. Finally, we conclude with a short appendix on the fat Cantor set and singular measures used in the examples.

\section{Examples}
We present some examples of applications of our theorem.

\begin{example}[Orthotropic power growth ]
We study the orthotropic case with different powers.
Let $F(t)=|t|^r/r$ and $G(t)=|t|^s/s$ with $r,s>1$. For instance, it can appear in the following minimization problem:
\begin{equation*}
  \inf \bigg\{  \int_\Omega F(\partial_1u)+G(\partial_2u)\dd x\text{ for } u\in W^{1,1}(\Omega) \text{ with } \partial_1u\in L^r(\Omega) \text{ and } \partial_2u\in L^s(\Omega) \bigg\}\,.
\end{equation*}

In this case for almost every $t$,
\[
 w_F(t)=(r-1)|t|^{r-2},\qquad
 w_G(t)=(s-1)|t|^{s-2}\,.
\]
Since, $r,s>1$, we can apply Theorem~\ref{thm:main} to locally Lipschitz solutions. The $\mathcal{C}^1$ regularity in this orthotropic power-growth setting is known by other methods, see e.g. \cite{BB,Bousquet,Ricciotti}.
\end{example}

For the second example, we construct a case where singular derivatives appear.

\begin{example}[An example with singular derivatives]
 Take two nonnegative locally integrable functions $w_F,w_G$ whose integrals are positive on every nonempty interval.
Let $\mu_F^s,\mu_G^s$ be positive, nonzero and nonatomic singular measures.
Then, we can define two increasing continuous functions $a,b$ by choosing their values at zero and prescribing:
\[
 \mathrm da=w_F\dd t+\mathrm d\mu_F^s,
 \qquad\mathrm db=w_G\dd t+\mathrm d\mu_G^s\,.
\]
We set $F(t)=\int_0^t a(s)\dd s$ and $G(t)=\int_0^t b(s)\dd s$. Therefore, $F,G\in \mathcal{C}^1(\R)$ are strictly convex. 

% On $J$, neither $a$ nor $b$ is locally absolutely continuous, because each distributional derivative has a singular part on every open subinterval of $J$. Additionally, $a$ and $b$ are not locally strongly increasing, namely, there is interval and constant $c>0$ such that:
% \[
% a(t)-a(s)\ge c(t-s)
% \]
% for every $t,s$ in the interval.
% Indeed, an inequality like this would lead to $w_F\ge c$ almost everywhere on the interval. However, the essential infimum of $w_F$ is zero. 
Moreover, \eqref{Hyp} holds and Theorem~\ref{thm:main} applies.

\end{example}

We conclude this section with a case where the degeneracy set is dense, showing that \eqref{Hyp} is different from the assumption of \cite[Theorem 1.1 \& Theorem 1.3]{LL}.

\begin{example}[A dense simultaneous-degeneracy regime]\label{ex:thick-laws}
Fix an interval $J=(-1,1)$. There is a measurable set $E\subset J$ such that
\begin{equation}\label{eq:thick}
 |E\cap I|>0,\qquad |I\setminus E|>0
 \qquad\text{for every nonempty open }I\subset J.
\end{equation}
The construction of such a set $E$ is detailed in the appendix.

Let $\mu$ be a finite nonatomic singular measure with full support on $J$, constructed as in the appendix, and set
\[
 \mathrm da=\mathrm db=\bigl(\mathbf1_E\mathbf1_J+\mathbf1_{\R\setminus J}\bigr)\dd t+\mathrm d\mu
\]
(where $\mu$ is extended by zero outside $J$). If we integrate once, we get continuous, strictly increasing maps $a,b$. If we integrate  again, we obtain $F,G\in \mathcal{C}^1(\R)$ that are strictly convex and satisfy \eqref{Hyp}. Thus, we can apply Theorem \ref{thm:main}.

Since $J$ is a bounded interval, $a$ and $b$ have linear growth at $\infty$. Therefore, this orthotropic integrand has quadratic growth. Hence, in this case, Equation \eqref{eq:main} has a Lipschitz solution.

By construction, for every subinterval of $J$, there exists a subset of positive measure, such that $w_F=w_G=0$ on this set. Additionally,  the singular parts of the derivatives have full support there. Consequently, on no subinterval of $J$, the map $a$ is locally Lipschitz and there is no interval and no constant $c>0$ such that:
\[
a(t)-a(s)\ge c(t-s)
\]
for every $t,s$ in the interval.
Indeed, an inequality like this would lead to $w_F\ge c$ almost everywhere on the interval. However, the essential infimum of $w_F$ is zero. The same result holds for $b$.

In the terminology of \cite{LL}, the lower-ellipticity degeneracy set $\mathcal{D}$ and the upper-ellipticity singularity set $\mathcal{S}$ of the map $G(s,t)=(a(s),b(t))$ both contain $J\times J$. Indeed, at almost every point of $J\setminus E$, the derivative of $a$ vanishes and these points are dense by \eqref{eq:thick}. Conversely, a nonzero singular measure with full support has arbitrarily large density ratios in each subinterval, producing a dense set of upper-singular values. The same holds for $b$. Thus their intersection is not finite, it is the whole square $J\times J$, and we can not apply \cite[Theorem~1.1]{LL} to obtain $\mathcal{C}^1$ regularity for this example. 
\end{example}

\section{Preliminary results}

In this section, we prove and state some results, which we will use in the main proofs.

\subsection{Computation of Hessian determinants.}
We begin with a computation of two  $2\times2$-Hessian determinants. Let us assume that $a:=F'$ and $b:=G'$ are smooth, $a',b'>0$ on $\R$, and that $u$ is smooth in a disk $B_R$.

Let us introduce some notation, put
\begin{equation*}
\begin{gathered}
 p:=\partial_1u,\qquad q:=\partial_2u,\qquad A:=a(p),\qquad B:=b(q),\\
 X:=\partial_1 A=-\partial_2 B,\qquad Y:=\partial_2p=\partial_1q.
\end{gathered}
\end{equation*}
The last equalities follow respectively from \eqref{eq:main} and from the fact that $\nabla u$ is curl-free. Since $\partial_1A=a'(p)\partial_1p$ and $\partial_2B=b'(q)\partial_2q$, we have
\begin{equation*}
 D^2u=\begin{pmatrix}
 \dfrac{X}{a'(p)}&Y\\[1mm]
 Y&-\dfrac{X}{b'(q)}
 \end{pmatrix}.
\end{equation*}
Moreover, $\partial_2A=a'(p)Y$ and $\partial_1B=b'(q)Y$ give
\begin{equation*}
 D(A,B)=\begin{pmatrix}
 X&a'(p)Y\\
 b'(q)Y&-X
 \end{pmatrix}.
\end{equation*}
Since, $a',b'$ are assumed to be positive here, if we compute the two determinants, we obtain the following inequalities :
\begin{equation}
 -\det D^2u=Y^2+\frac{X^2}{a'(p)b'(q)}\ge Y^2\label{eq:detu}\,,
 \end{equation}
 and
 \begin{equation*}
      -\det D(A,B)=X^2+a'(p)b'(q)Y^2\ge X^2\,.
 \end{equation*}

Additionally, we can notice that the vector field $(-B,A)$ is curl-free since $\partial_1 A+\partial_2 B=0$. Hence, there exists $v\in\mathcal{C}^\infty(B_R)$ such that $\nabla v=(-B,A)$ and
\begin{equation*}
     D^2v=\begin{pmatrix}
 -b'(q)Y&X\\
 X&a'(p)Y
 \end{pmatrix}\,.
\end{equation*}
We obtain
\begin{equation}\label{eq:detv}
    -\det D^2v=X^2+a'(p)b'(q)Y^2\ge X^2\,.
\end{equation}

We use these two estimates in combination with the following result in Proposition \ref{prop:smooth}.

\begin{lemma}\label{lem:null}
    Let $U\subset\R^2$ be open. If $w\in C^2(U)$ and $\theta\in C_c^\infty(U)$, then
\begin{equation}\label{eq:null}
 \int_U\theta(-\det D^2w)\dd x
 =\frac{1}{2}\int_U\Bigl(
 \partial_{22}\theta (\partial_1w)^2+\partial_{11}\theta(\partial_2w)^2-2\partial_{12}\theta\partial_1w\partial_2w
 \Bigr)\dd x.
\end{equation}
In particular,
\begin{equation}\label{eq:nullbound}
 \left|\int_U\theta\det D^2w\dd x\right|
 \le C\|D^2\theta\|_{L^\infty(U)}
 \int_{\operatorname{supp}\theta}|\nabla w|^2\dd x.
\end{equation}
In fact, the result continues to hold for $w\in W^{2,2}_{\mathrm{loc}}(U)$.
\end{lemma}

\begin{proof}
    For a smooth function $w$, we can differentiate and obtain:
\begin{equation*}
\begin{split}
 \partial_{22}((\partial_1w)^2)&=2(\partial_{12}w)^2+2\partial_1w\partial_{122}w\,,\\
 \partial_{11}((\partial_2w)^2)&=2(\partial_{12}w)^2+2\partial_2w\partial_{112}w\,,\\
 \partial_{12}(\partial_1w\partial_2w)&=\partial_{112}w\partial_2w+\partial_{11}w\partial_{22}w
 +(\partial_{12}w)^2+\partial_1w\partial_{122}w\,.
\end{split}
\end{equation*}
Therefore,
\begin{equation}\label{eq:pointnull}
 -\det D^2w
 =\frac12\bigl(\partial_{22}((\partial_1w)^2)
 +\partial_{11}((\partial_2w)^2)-2\partial_{12}(\partial_1w\partial_2w)\bigr)\,.
\end{equation}
If we integrate \eqref{eq:pointnull} against $\theta$ and perform two integrations by parts, we get \eqref{eq:null}. The inequality \eqref{eq:nullbound} follows by Cauchy--Schwarz. 

If we want to extend the results to $W^{2,2}_{\mathrm{loc}}$ functions, we just have to approximate $w$ by smooth maps on the compact set $\operatorname{supp} \theta$.
\end{proof}

\subsection{Regularization method}
In this subsection, we approximate the functions $F$ and $G$ by smooth maps such that the approximated equations have only one solution, which is smooth.

We consider a disk $B_R\Subset\Omega$ and choose
\begin{equation}\label{eq:M}
 M>2+\|\nabla u\|_{L^\infty(B_R)}\,.
\end{equation}
We begin with a  modification of the integrands outside $B_M(0)$. Set
\begin{equation*}
 \widehat F(t)=\begin{cases}
 F(-M)+F'(-M)(t+M)+\tfrac12(t+M)^2,&t<-M,\\
 F(t),&-M\le t\le M,\\
 F(M)+F'(M)(t-M)+\tfrac12(t-M)^2,&t>M,
 \end{cases}
\end{equation*}
and define $\widehat G$ analogously using $G$. We still have $\widehat F,\widehat G\in\mathcal{C}^1(\R)$ and strictly convex.

We have the following estimates :
\begin{equation}\label{eq:bounds}
    \begin{split}
        c(t^2+s^2)-C&\le\widehat F(t)+\widehat G(s)
 \le C(1+t^2+s^2),\\
 |\widehat F'(t)|+|\widehat G'(s)|&\le C(1+|t|+|s|),
    \end{split}
\end{equation}
for $c$ and $C$ depending on $F,G$ and $M$.

Then, we regularize $\widehat F$ and $\widehat G$. Choose $\rho\in C_c^\infty((-1,1))$, $\rho\ge0$, $\int\rho=1$, a classical approximate identity.
For a sequence $\{\eps_n\}_{n\in\mathbb{N}}$ decreasing to zero,  we define
\begin{equation*}
 F_n=\widehat F*\rho_{\eps_n}+\frac{\eps_n}{2}t^2,
 \qquad G_n=\widehat G*\rho_{\eps_n}+\frac{\eps_n}{2}t^2,
 \qquad a_n=F_n',\quad b_n=G_n'.
\end{equation*}
Hence, for every $n\in\mathbb{N}$, $F_n$ and $G_n$ are smooth strictly convex maps satisfying:
\begin{equation}\label{eq:strong}
     \eps_n\le a_n'(t),b_n'(t)\le L_n \text{ for every }t\in\R\,,
\end{equation}
where $L_n$ might go to $+\infty$ when $n$ goes to $+\infty$.

When $\eps_n\le 1$, \eqref{eq:bounds} and the convolution products give :
\begin{equation}\label{eq:Unifbounds}
    \begin{split}
 c(t^2+s^2)-C&\le F_n(t)+G_n(s)\le C(1+t^2+s^2),\\
 |a_n(t)|+|b_n(s)|&\le C(1+|t|+|s|)\,,\\
\end{split}
\end{equation}
and $ a_n\rightarrow\widehat F'$, $
 b_n\rightarrow\widehat G'$
 uniformly on every compact interval.

We can consider the following Dirichlet problem:
\begin{equation}\label{eq:min}
 \min\left\{\int_{B_R}\bigl(F_n(\partial_1w)+G_n(\partial_2w)\bigr)\dd x:
 w-u\in W_0^{1,2}(B_R)\right\}.
\end{equation}
By quadratic growth and convexity of $F_n$ and $G_n$, and Lipschitz regularity of $u$, this problem is well defined and has a solution. By strict convexity of $F_n$ and $G_n$ this minimizer is unique. Let us call this minimizer $u_n$, it is a solution of the elliptic equation :
\begin{equation}\label{eq:nPDE}
  \partial_1(a_n(\partial_1u_n))+\partial_2(b_n(\partial_2u_n))=0
 \quad\text{in }\mathscr D'(B_R).
\end{equation}
By strong ellipticity from \eqref{eq:strong}, $u_n\in W^{2,2}_{\rm loc}(B_R)$. Moreover, since $a_n$ and $b_n$ are smooth, we can use the De Giorgi--Nash estimates, Schauder estimates and bootstrapping arguments to prove that $u_n\in \mathcal{C}^\infty(B_R)$.

We also introduce: 
\begin{equation}\label{eq:defn}
 p_n:=\partial_1u_n\,,\quad q_n:= \partial_2u_n\,,\quad   A_n:=a_n(p_n)\,\text{ and } B_n:=b_n(q_n)\,.
\end{equation}

\begin{remark}
    We do not have that the sequence $(u_n)_{n\in\mathbb{N}}$ is uniformly bounded in $W^{1,\infty}(B_R)$.
\end{remark}

\subsection{Transformation using the strict monotonicity}
In this subsection, we define a transformation using \eqref{Hyp}. This is the main new idea of the paper.  This transformation is useful because our original problem is not uniformly elliptic.
For every $s\in\R$, we set
\begin{equation}\label{eq:TF}
 T_F(s)=\int_0^s\frac{w_F(t)}{1+w_F(t)}\dd t\,,
 \qquad T_G(s)=\int_0^s\frac{w_G(t)}{1+w_G(t)}\dd t\,.
\end{equation}
The integrals are oriented if $s<0$. Both functions are absolutely continuous and $1$-Lipschitz, since their almost-everywhere derivatives are bounded by one. Thanks to the assumption \eqref{Hyp}, the transformations are strictly increasing: for $\alpha<\beta$ the set on which $w_F>0$ inside $(\alpha,\beta)$ has positive measure, hence
\[
 T_F(\beta)-T_F(\alpha)
 =\int_\alpha^\beta\frac{w_F(t)}{1+w_F(t)}\dd t>0.
\]
The same argument applies to $T_G$. Therefore both transformations have a continuous inverse defined on its image. For the smooth approximations, we define the same way:
\begin{equation}\label{eq:TFn}
 T_{F,n}(s)=\int_0^s\frac{a_n'(t)}{1+a_n'(t)}\dd t,
 \qquad
 T_{G,n}(s)=\int_0^s\frac{b_n'(t)}{1+b_n'(t)}\dd t.
\end{equation}
By \eqref{eq:strong} these two maps are smooth, strictly increasing, $1$-Lipschitz and vanish at the origin.
Moreover, we have the following convergence result.

\begin{lemma}\label{lem:transform}
For every compact interval $I\Subset(-M,M)$,
\begin{equation*}
 T_{F,n}\rightarrow T_F,\qquad
 T_{G,n}\rightarrow T_G
 \quad\text{uniformly on }I.
\end{equation*}
\end{lemma}

\begin{proof}
    The distributional derivative of $\widehat F'$ agrees with the measure $\mathrm da$ on $(-M,M)$. Moreover,
\begin{equation}\label{eq:measureconv}
 a_n'(t)=(\rho_{\eps_n}*\mathrm D\widehat F')(t)+\eps_n.
\end{equation}
At almost every $t\in(-M,M)$, the density of the measure $\mathrm da$ exists and equals its Radon--Nikod\'ym derivative $w_F(t)$. If we  apply the differentiation theorem for Radon measures to \eqref{eq:measureconv} to both the absolutely continuous part and the singular of $ D\widehat F'$, we get:
\begin{equation}\label{eq:aederiv}
 a_n'(t)\rightarrow w_F(t)
 \quad\text{for a.e. }t\in(-M,M).
\end{equation}
If we  apply the bounded continuous function $\theta(t)=t/(1+t)$, $t\geq 0$, to the previous equation \eqref{eq:aederiv}, we obtain:
\[
 \frac{a_n'(t)}{1+a_n'(t)}\rightarrow
 \frac{w_F(t)}{1+w_F(t)}\quad\text{for a.e. }t\in(-M,M).
\]
These functions are bounded by one. Hence, we can apply the dominated convergence to obtain the convergence in $L^1(J)$ for each compact interval $J\Subset(-M,M)$. Let us choose $J$ containing $I$ and $0$. By definitions \eqref{eq:TF} and \eqref{eq:TFn}, and the triangle inequality, we obtain
\[
 \sup_{s\in I}|T_{F,n}(s)-T_F(s)|
 \le\int_J\left|\frac{a_n'}{1+a_n'}-
 \frac{w_F}{1+w_F}\right|\dd t\rightarrow0.
\]
The proof for $T_{G,n}$ is identical.
\end{proof}

\begin{remark}
Since our problem can be both singular and degenerated, we are not able to prove a uniform $\mathcal{C}^1$ regularity on $u_n$ or even on the stress $(a_n(p_n),b_n(q_n))$  as in \cite{Lledos}. However, we manage to prove the uniform continuity of $f_n=T_{F,n}(p_n)$ and $g_n=T_{G,n}(q_n)$. In fact, the transformations
 using $\frac{w}{1+w}$ are defined in order to control  both small and large
approximate derivatives.
\end{remark}

\section{Uniform estimates and convergences}
The goal of this section is to obtain some uniform estimates on $\{u_n\}_{n\in\mathbb{N}}$ in order to prove the $\mathcal{C}^1$ regularity for the Lipschitz solution of \eqref{eq:main}.

\subsection{Sobolev estimates}
We begin this subsection with uniform Sobolev estimates for $\{u_n\}_{n\in\mathbb{N}}$.

\begin{lemma}\label{lem:energy}
    The sequence $u_n$ defined by \eqref{eq:min} satisfies
\begin{equation}\label{eq:unifenergy}
 \sup_n\int_{B_R}|\nabla u_n|^2\dd x<\infty,
\end{equation}
and
\begin{equation}\label{eq:unifstress}
 \sup_n\int_{B_R}\Bigl(
 |a_n(\partial_1u_n)|^2+|b_n(\partial_2u_n)|^2\Bigr)\dd x<\infty.
\end{equation}
\end{lemma}

\begin{proof}
    By minimality of $u_n$, 
    \begin{equation*}
         \int_{B_R}\bigl(F_n(\partial_1u_n)+G_n(\partial_2u_n)\bigr)\dd x
 \le\int_{B_R}\bigl(F_n(p)+G_n(q)\bigr)\dd x\,.
    \end{equation*}
    Since $ M>2+\|\nabla u\|_{L^\infty(B_R)}$, this last quantity can be bounded by $ C_M|B_R|$.

The lower bound in \eqref{eq:Unifbounds} gives \eqref{eq:unifenergy}. The uniform bound on the growth of $a_n,b_n$ in \eqref{eq:Unifbounds} then gives \eqref{eq:unifstress}. 
\end{proof}

We prove another Sobolev estimate but this time for second derivatives.

\begin{proposition}\label{prop:smooth}
Let $u_n$ be defined by \eqref{eq:min} and $A_n,B_n$ defined by \eqref{eq:defn}. Set  $X_n=\partial_1 (a_n(p_n))=-\partial_2(b_n(q_n))$ and $Y_n=\partial_2 p_n=\partial_1q_n$. If $B_r\subset B_R$, then
\begin{equation*}
 \int_{B_r}(|X_n|^2+|Y_n|^2)\dd x
 \le\frac{C}{(R-r)^2}\int_{B_R}
 \bigl(p_n^2+q_n^2+|A_n|^2+|B_n|^2\bigr)\dd x\,.
\end{equation*}
The constant $C$ is independent of upper and lower ellipticity constants.
\end{proposition}

\begin{proof}
    Let $d=R-r$ and take $\eta\in C_c^\infty(B_R)$ with
\[
 0\le\eta\le1,\qquad \eta=1\text{ on }B_r,
 \qquad |D\eta|\le\frac{2}{d},\qquad
 |D^2\eta|\le\frac{2}{d^2}.
\]
 We set  $\theta=\eta^2$. Since
$D^2\theta=2\eta D^2\eta+2D\eta\otimes D\eta$, we get
\begin{equation}\label{eq:cut}
 \|D^2\theta\|_\infty\le \frac{12}{d^2}\,.
\end{equation}
Thanks to the inequalities \eqref{eq:detu} and \eqref{eq:detv} we have
\begin{equation}\label{eq:detcompare}
 \int_{B_R}\eta^2(|X_n|^2+|Y_n|^2)\dd x
 \le\int_{B_R}\eta^2(-\det D^2u_n-\det D^2v_n)\dd x\,,
\end{equation}
where $v_n$ is obtained thanks to the fact that $(-B_n,A_n)$ is curl-free.

% We are free to center the stress: replacing $A_n,B_n$ by
% $A_n-a_n(0),B_n-b_n(0)$ does not change their derivatives or the fact that 
% \begin{equation*}
%      \partial_1A_n+\partial_2B_n=0,\qquad \partial_2p_n=\partial_1q_n\,.
% \end{equation*}
% Let $v_{n,0}$ be the associated centered potential, namely :
% \[
%  \nabla v_{n,0}=\bigl(-(B_n-b_n(0)),A_n-a_n(0)\bigr),
%  \qquad D^2v_{n,0}=D^2v_n.
% \]
If we apply Lemma~\ref{lem:null} to $u_n$ and $v_n$ with $\theta=\eta^2$, combining  \eqref{eq:nullbound}, \eqref{eq:cut} and \eqref{eq:detcompare} give
\[
 \int_{B_R}\eta^2(|X_n|^2+|Y_n|^2)\dd x
 \le\frac{12}{d^2}\int_{B_R}
 \bigl(|\nabla u_n|^2+|\nabla v_n|^2\bigr)\dd x.
\]
Since $|\nabla u_n|^2=p_n^2+q_n^2$ and
$|\nabla v_n|^2=|A_n|^2+|B_n|^2$, the desired estimate follows. 
\end{proof}

\begin{remark}
  Consequently, if we combine the two previous results, for each $r<R$,
\begin{equation*}
 \sup_n\int_{B_r}(|X_n|^2+|Y_n|^2)\dd x<\infty.
\end{equation*}  
\end{remark}

\subsection{Convergence of the stress.}
In this subsection, we prove the $L^2$ convergence of the stress and of our transformations.

\begin{lemma}\label{lem:strong}
For every $n\in\mathbb{N}$, we set $p_n=\partial_1u_n$, $q_n=\partial_2u_n$ and $p=\partial_1u$, $q=\partial_2u$. Then
\begin{equation}\label{eq:gradstrong}
 p_n\rightarrow p,\qquad q_n\rightarrow q
 \quad\text{strongly in }L^2(B_R),
\end{equation}
and
\begin{equation}\label{eq:stressstrong}
 a_n(p_n)\rightarrow a(p),\qquad
 b_n(q_n)\rightarrow b(q)
 \quad\text{strongly in }L^2(B_R).
\end{equation}
\end{lemma}

\begin{proof}
\emph{Step 1.}
Since $|p|,|q|\le M-2$ almost everywhere, $\widehat F'(p)=a(p)$ and $\widehat G'(q)=b(q)$. Thus \eqref{eq:weak} is also the weak equation for the quadratic modified integrands evaluated at $u$. Because the stress belong to $L^2(B_R)$, both this equation and \eqref{eq:nPDE} extend by density to $W_0^{1,2}(B_R)$ test functions. If we subtract them and test with $u_n-u$, we find
\begin{equation}\label{eq:defect}
\begin{aligned}
0\le I_n:&=\int_{B_R}\bigl(
 (a_n(p_n)-a_n(p))(p_n-p)
+(b_n(q_n)-b_n(q))(q_n-q)\bigr)\dd x\\
&=\int_{B_R}\bigl(
 (a(p)-a_n(p))(p_n-p)
+(b(q)-b_n(q))(q_n-q)\bigr)\dd x.
\end{aligned}
\end{equation}
Here the nonnegativity comes from the monotonicity of $a_n,b_n$ and we use it in \textit{Step 2} and \textit{Step 3}. By \eqref{eq:Unifbounds} and since $p,q\in[-M+2,M-2]$ almost everywhere,
\[
 \|a_n(p)-a(p)\|_{L^\infty(B_R)}
 +\|b_n(q)-b(q)\|_{L^\infty(B_R)}\rightarrow0.
\]
The differences $p_n-p$ and $q_n-q$ are uniformly bounded in $L^2(B_R)$ by Lemma~\ref{lem:energy}. Hence, by H\"older's inequality in \eqref{eq:defect} we get that
\begin{equation}\label{eq:defectzero}
 I_n\rightarrow0.
\end{equation}

\smallskip
\noindent\emph{Step 2.} In this step we prove the convergence in measure of $p_n$ and $q_n$ to $p$ and $q$, respectively.
Fix $\delta>0$ and $K>M+1$. On the compact set
\[
 \mathcal K_{\delta,K}=
 \{(s,t):|s|\le K,\ |t|\le M-1,\ |s-t|\ge\delta\}
\]
the continuous map
$(\widehat F'(s)-\widehat F'(t))(s-t)$ is positive. The set is compact, so its minimum is $m_{\delta,K}>0$. By  our regularization method, the convergence $a_n\to\widehat F'$ is uniform on $[-K,K]$, hence for all sufficiently large $n$,
\begin{equation}\label{eq:gap}
 (a_n(s)-a_n(t))(s-t)\ge\frac12m_{\delta,K}
 \quad\text{on }\mathcal K_{\delta,K}.
\end{equation}
The same inequality holds with $\widehat G'$ and $b_n$. Combining the nonnegative integrands in \eqref{eq:defect} and \eqref{eq:gap} gives
\[
 \begin{split}
 |\{x\in B_R:|p_n|\le K,\ |p_n-p|\ge\delta\}|&\le C_{\delta,K}I_n,\\
 |\{x\in B_R:|q_n|\le K,\ |q_n-q|\ge\delta\}|&\le C_{\delta,K}I_n\,,
 \end{split}
\]
where $C_{\delta,K}=\frac{2}{m_{\delta,K}}$.
On the complement, Chebyshev's inequality and \eqref{eq:unifenergy} give
\[
 |\{|p_n|>K\}|+|\{|q_n|>K\}|\le\frac{C}{K^2}.
\]
First let $n\to\infty$ and then $K\to\infty$. We conclude that
\begin{equation}\label{eq:measure}
 p_n\to p,\qquad q_n\to q\qquad\text{in measure on }B_R.
\end{equation}

\smallskip
\noindent\emph{Step 3.} In this step, we prove \eqref{eq:gradstrong}.
We now use our regularization formulas. When $r>M+1$ or $r<-M-1$, the mollification is entirely contained in a quadratic part. Therefore
\begin{equation}\label{eq:tailexact}
 a_n'(r)=1+\eps_n\ge1
 \quad\text{for }|r|>M+1,
\end{equation}
and the same assertion is true for $b_n'$. We choose a fixed $K\ge2(M+2)$. For $s\ge K$ and $|t|\le M-1$, we have $s/2>M+1$ and $t<s/2$. By monotonicity and \eqref{eq:tailexact},
\[
 a_n(s)-a_n(t)\ge a_n(s)-a_n(s/2)
 =\int_{s/2}^s a_n'(r)\dd r\ge\frac{s}{2}.
\]
Since $s-t\le s+M\le\tfrac32s$, this gives
\[
 (a_n(s)-a_n(t))(s-t)\ge\frac13|s-t|^2.
\]
For $s\le-K$,  we integrate $a_n'$ on $[s,s/2]$ instead and obtain the same inequality. Hence, 
\begin{equation}\label{eq:tailgap}
 (a_n(s)-a_n(t))(s-t)\ge \frac{1}{3}|s-t|^2
 \quad\text{if }|s|\ge K,\ |t|\le M-1,
\end{equation}
uniformly in $n$. We can apply the exact same argument to $b_n$. As the integrands in \eqref{eq:defect} are nonnegative, \eqref{eq:tailgap} and \eqref{eq:defectzero} show that
\begin{equation}\label{eq:tailsmall}
 \int_{\{|p_n|\ge K\}}|p_n-p|^2\dd x
 +\int_{\{|q_n|\ge K\}}|q_n-q|^2\dd x\rightarrow0.
\end{equation}
On the complementary sets $|p_n-p|$ and $|q_n-q|$ are bounded by $K+M$. Thanks to the convergence in measure \eqref{eq:measure} obtained in the previous step, their squares converge to zero in $L^1$ on those sets. Together with \eqref{eq:tailsmall}, this proves \eqref{eq:gradstrong}.

\smallskip
\noindent\emph{Step 4.} In this step we prove \eqref{eq:stressstrong}.
The locally uniform convergence of $a_n$ to $\widehat F'$ and \eqref{eq:measure} imply $a_n(p_n)\to\widehat F'(p)=a(p)$ in measure. Indeed, for any fixed large $K$, this is immediate on $\{|p_n|\le K\}$, while its complement has arbitrarily small measure by \eqref{eq:unifenergy}. The same argument holds for $b_n$. Moreover, the second estimate in \eqref{eq:Unifbounds} gives
\[
 |a_n(p_n)|^2+|b_n(q_n)|^2
 \le C\bigl(1+|p_n|^2+|q_n|^2\bigr).
\]
Since we have just proved the $L^2$ convergence of $p_n,q_n$ to $p,q$, we have also uniform integrability of $|p_n|^2+|q_n|^2$. Hence the family of squared stress is also uniformly integrable. Finally, Vitali's convergence theorem gives \eqref{eq:stressstrong}.

\end{proof}

We finish this section with the proof that our transformations for smooth problems converge to the transformation of the original problem.

\begin{lemma}\label{lem:transbound}
Let
\[
 f_n=T_{F,n}(p_n),\qquad g_n=T_{G,n}(q_n).
\]
For every $r<R$ the sequences $(f_n)$ and $(g_n)$ are uniformly bounded in $W^{1,2}(B_r)$, and we have the pointwise estimate :
\begin{equation}\label{eq:transgrad}
 |\nabla f_n|^2+|\nabla g_n|^2\le2(|X_n|^2+|Y_n|^2).
\end{equation}
Moreover,
\begin{equation}\label{eq:strongtrans}
 f_n\rightarrow T_F(p),\qquad
 g_n\rightarrow T_G(q)
 \quad\text{strongly in }L^2(B_R).
\end{equation}
\end{lemma}

\begin{proof}
Thanks to the chain rule for the smooth functions and the fact that
$X_n=a_n'(p_n)\partial_1p_n$, $\partial_2p_n=\partial_1q_n=Y_n$, and
$\partial_2q_n=-X_n/b_n'(q_n)$, we  can compute:
\begin{equation}\label{eq:components}
\begin{aligned}
 \partial_1 f_n&=\frac{X_n}{1+a_n'(p_n)},&
 \partial_2 f_n&=\frac{a_n'(p_n)}{1+a_n'(p_n)}Y_n,\\
\partial_1 g_n&=\frac{b_n'(q_n)}{1+b_n'(q_n)}Y_n,&
 \partial_2 g_n&=-\frac{X_n}{1+b_n'(q_n)}.
\end{aligned}
\end{equation}
In \eqref{eq:components} each quantity in front of $X_n$ and $Y_n$ is bounded by one, hence, we have \eqref{eq:transgrad}. Since the transformations $T_F$ and $T_G$ are $1$-Lipschitz and vanish at zero, we get that
$|f_n|\le|p_n|$ and $|g_n|\le|q_n|$. Thanks to Lemma~\ref{lem:energy} we have the local uniform $W^{1,2}$ bounds.

Once again thanks to the $1$-Lipschitz regularity, we have:
\[
 |T_{F,n}(p_n)-T_F(p)|
 \le |p_n-p|+|T_{F,n}(p)-T_F(p)|.
\]
As stated in \eqref{eq:M}, the original $p$ takes values in the compact interval
$[-M+2,M-2]\Subset(-M,M)$. The first term tends to zero in $L^2$ by Lemma~\ref{lem:strong}, and the second tends uniformly to zero by Lemma~\ref{lem:transform}. This proves the first  part of \eqref{eq:strongtrans} with $f_n$. We can prove the second part the same way.
\end{proof}

\subsection{Continuity estimates}

In this subsection, we prove the uniform continuity estimates as in \cite{DeSilvaSavin,Lledos,LL}. 
For a bounded function $f$ on a set $E$ write $\osc_E f=\sup_E f-\inf_E f$;

\begin{lemma}\label{lem:osc}
Let $U\subset\R^2$ be open and $f\in W^{1,2}_{\mathrm{loc}}(U)$. Assume that for every disk $D\Subset U$ the weak maximum and minimum principles hold in the form
\begin{equation}\label{eq:weakmax}
 \esssup_D f\le \esssup_{\partial D}f,
 \qquad
 \essinf_D f\ge \essinf_{\partial D}f,
\end{equation}
whenever the Sobolev trace on the circle has its one-dimensional representative. Then $f$ has a continuous representative, and for concentric disks
$B_\rho(x_0)\subset B_R(x_0)\Subset U$,
\begin{equation}\label{eq:logosc}
 \bigl(\osc_{B_\rho(x_0)} f\bigr)^2
 \le\frac{2\pi}{\log(R/\rho)}
 \int_{B_R(x_0)}|\nabla f|^2\dd x\,,
\end{equation}
where  $\osc_E f=\sup_E f-\inf_E f$.
It is enough that \eqref{eq:weakmax} hold, for every choice of center $x_0$, for almost every concentric circle.
\end{lemma}
\begin{proof}
Fix $x_0$ and $0<\rho<R$. By Fubini's theorem, for almost every $s\in(\rho,R)$ the restriction of $f$ to $\partial B_s(x_0)$ belongs to $W^{1,2}(\partial B_s(x_0))$. On that circle such a function has an absolutely continuous representative. The absolute continuity with Cauchy--Schwarz inequality give
\begin{equation}\label{eq:circle}
\begin{split}
 \bigl(\osc_{\partial B_s(x_0)}f\bigr)^2
 &\le\left(\int_{\partial B_s(x_0)}|\nabla f|\dd\mathcal H^1\right)^2\\
 &\le 2\pi s\int_{\partial B_s(x_0)}|\nabla f|^2\dd\mathcal H^1.
\end{split}
\end{equation}
The weak maximum and minimum principles on $B_s(x_0)$ gives
$\osc_{B_\rho(x_0)}f\le\osc_{\partial B_s(x_0)}f$ for almost every $s>\rho$. Therefore
\[
 \frac{(\osc_{B_\rho(x_0)}f)^2}{s}
 \le2\pi\int_{\partial B_s(x_0)}|\nabla f|^2\dd\mathcal H^1.
\]
If we integrate from $\rho$ to $R$  this gives  \eqref{eq:logosc}.
The continuity comes from this control on $\osc_{B_\rho(x_0)}f$ by a quantity going to $0$ when $\rho \to0$.

\end{proof}

We prove that our transformation $f_n=T_{F,n}(p_n)$ and
$g_n=T_{G,n}(q_n)$ satisfy the maximum and minimum principles.

\begin{lemma}\label{lem:max}
For every $n$, the functions $f_n=T_{F,n}(p_n)$ and
$g_n=T_{G,n}(q_n)$ satisfy the maximum and minimum principles on each closed disk compactly contained in $B_R$.
\end{lemma}
\begin{proof}
We differentiate the smooth equation \eqref{eq:nPDE} with respect to $x_j$, $j=1,2$. Both $\xi=p_n$ and $\xi=q_n$ are solutions of :
\begin{equation}\label{eq:linearized}
 \partial_1\bigl(a_n'(p_n)\partial_1\xi\bigr)
 +\partial_2\bigl(b_n'(q_n)\partial_2\xi\bigr)=0.
\end{equation}
For a fixed $n$, the diagonal matrix
\begin{equation*}
    \begin{pmatrix}
        a_n'(p_n)&0\\0&b_n'(q_n)
    \end{pmatrix}
\end{equation*}
is uniformly elliptic thanks to \eqref{eq:strong}. By the weak maximum principle for linear divergence-form equations, we have that :
\begin{equation*}
 \esssup_D \xi\le \esssup_{\partial D}\xi\,.
\end{equation*}
The minimum principle follows with the same argument:
\begin{equation*}
 \essinf_D \xi\ge \essinf_{\partial D}\xi\,.
\end{equation*}
Since  $p_n$ and $q_n$ are smooth, we work with the
 classical maps on the boundary of the disks. Finally, both functions in \eqref{eq:TFn} are strictly increasing. Hence, if we apply $T_{F,n}$ and $T_{G,n}$, the inequalities do not change. Thus, the same inequalities hold with $f_n$ and $g_n$ instead of $\xi$. 
\end{proof}

Combining Lemmata~\ref{lem:transbound}, \ref{lem:osc} and $\ref{lem:max}$ give a uniform modulus of continuity for $f_n$ and $g_n$. We detail this in the following proposition.

\begin{proposition}\label{lem:compact}
On every compact subset $K\Subset B_R$, the families $(f_n)_{n\in\mathbb{N}}$ and $(g_n)_{n\in\mathbb{N}}$ are equicontinuous and uniformly bounded. Moreover, their locally uniform  limits, up to a subsequence, agree almost everywhere with $T_F(p)$ and $T_G(q)$, respectively.
\end{proposition}
\begin{proof}
Fix $K\Subset B_R$ and $R_0>0$  small such that
$B_{2R_0}(x)\Subset B_R$ for every $x\in K$. By Lemma~\ref{lem:transbound} and a finite covering argument, there is $D_K<\infty$ such that
\[
 \int_{B_{2R_0}(x)}(|\nabla f_n|^2+|\nabla g_n|^2)\dd x\le D_K\,.
\]
Lemmata~\ref{lem:osc} and \ref{lem:max} imply, for $0<\rho<R_0$,
\begin{equation*}
 \osc_{B_\rho(x)}f_n
 +\osc_{B_\rho(x)}g_n
 \le\frac{C D_K^{1/2}}{\sqrt{\log(R_0/\rho)}}.
\end{equation*}
This proves equicontinuity on $K$.

To obtain uniform boundedness, we use the uniform $L^2$ bound from Lemma~\ref{lem:transbound} and we fix some $0<\rho_0<R_0$. For any $x\in K$,
\[
 |f_n(x)|\le |(f_n)_{B_{\rho_0}(x)}|
 +\osc_{B_{\rho_0}(x)}f_n
 \le |B_{\rho_0}|^{-1/2}\|f_n\|_{L^2(B_R)}+\frac{C D_K^{1/2}}{\sqrt{\log(R_0/\rho_0)}}\,,
\]
the same estimate holds for $g_n$.

By Arzel\`a--Ascoli and a diagonal process we obtain, up to a subsequence, two local uniform limits of  $(f_n)_{n\in\mathbb{N}}$ and $(g_n)_{n\in\mathbb{N}}$ on $B_R$. By \eqref{eq:strongtrans}, both limits agree almost everywhere with  $T_F(p)$ and $T_G(q)$, respectively.
\end{proof}

\section{Proofs of the main results}

We begin with the proof of Theorem \ref{thm:main}.

\begin{proof}[Proof of Theorem~\ref{thm:main}]
We fix $B_R\Subset\Omega$ and we perform the approximation of Section~3. Thanks to Proposition~\ref{lem:compact} we obtain a subsequence, still indexed by $n$, for which
\[
 f_n\rightarrow f,\qquad g_n\rightarrow g
 \quad\text{locally uniformly in }B_R,
\]
where $f,g$ are continuous. However, their $L^2$ limits can be obtained with \eqref{eq:strongtrans}; hence
\begin{equation}\label{eq:identify}
 f=T_F(p),\qquad g=T_G(q)
 \quad\text{almost everywhere in }B_R.
\end{equation}
By \eqref{Hyp}, $T_F$ and $T_G$ are strictly increasing and continuous. Therefore, they are invertible on compact subsets and their inverse functions are continuous on their respective images. On $B_R$, we have
$|p|\le M-1$ and $|q|\le M-1$ almost everywhere. Since $T_F$ is increasing, \eqref{eq:identify} gives
$T_F(-M-1)\le f\le T_F(M+1)$ almost everywhere on $B_R$. Continuity of $f$ makes the same inequalities valid at every point of $B_R$. Thus the range of $f$ over $B_R$ is contained in the compact interval
$T_F([-M-1,M+1])$, on which $T_F^{-1}$ is continuous. Similarly, the range of $g|_{B_R}$ is contained in $T_G([-M-1,M+1])$. 
Hence, 
\[
 \widetilde p=T_F^{-1}(f),\qquad
 \widetilde q=T_G^{-1}(g)
\]
are continuous on $B_R$. By equation \eqref{eq:identify}, we have $\widetilde p=p=:u_1$ and $\widetilde q=q=:u_2$ almost everywhere. Hence $\nabla u$ has a continuous representative.
 This proves the theorem.
\end{proof}

We give the proof of Corollary \ref{coro:1} and Corollary \ref{coro:app}.

\begin{proof}[Proof of Corollary \ref{coro:1}]
      Let $F,G\in \mathcal{C}^1(\R)$ be strictly convex  with $F',G'\in W^{1,1}_{\mathrm{loc}}(\R)$. Then,
      \begin{equation*}
           \int_\alpha^\beta w_F(t)\dd t = F'(\beta)-F'(\alpha)>0,
\quad\text{for all }-\infty<\alpha<\beta<\infty\,.
      \end{equation*}
      The same holds true for $G$. Therefore, we can apply Theorem \ref{thm:main}.
\end{proof}

\begin{proof}[Proof of Corollary \ref{coro:app}]
    Let $F,G\in \mathcal{C}^1(\R)$ be strictly convex such that for every interval $I\subset\R$ there exist $I_F$ and $I_G$ two subintervals such that
    \[ \mu_F^s(I_F)=\mu_G^s(I_G)=0\,.\]
    Then, for all $-\infty<\alpha<\beta<\infty$, if we set $I=(\alpha,\beta)$ we have
    \[
    \int_\alpha^\beta w_F(t)\dd t\geq \int_{I_F} w_F(t)\dd t\geq 0\,.
    \]
    If this last integral is zero, then $w_F=0$ almost everywhere on $I_F$. Since, $\mu_F^s(I_F)=0$, this means that $F$ is not strictly convex. Therefore,
    \[
    \int_\alpha^\beta w_F(t)\dd t>0 \text{ and }  \int_\alpha^\beta w_G(t)\dd t>0\,.\]
    Hence, we can apply Theorem \ref{thm:main}.
\end{proof}

We conclude this paper with the proof of  Corollary \ref{coro:modintro} on the computation of the modulus of continuity of $\nabla u$. For $M>0$ and $\delta\ge0$ we define
\begin{equation}\label{eq:invmod}
 \omega_{F,M}(\delta)=\sup\bigl\{|s-t|:
 s,t\in[-M,M],\ |T_F(s)-T_F(t)|\le\delta\bigr\},
\end{equation}
and we define $\omega_{G,M}$ in the same way. They are moduli of continuity of the inverse transformations \(T_F^{-1}\) and \(T_G^{-1}\), restricted to the compact intervals \(T_F([-M,M])\) and \(T_G([-M,M])\), respectively.

The Lipschitz continuity of $T_F$ and $T_G$ gives
\begin{equation*}
 \lim_{\delta\downarrow0}\omega_{F,M}(\delta)
 =\lim_{\delta\downarrow0}\omega_{G,M}(\delta)=0.
\end{equation*}
% For a continuous vector field we use the coordinate oscillation
% $\osc_E^{(1)}\nabla u:=\osc_Eu_1+\osc_Eu_2$; it dominates the Euclidean diameter of $\nabla u(E)$.

\begin{corollary}\label{cor:mod}
Let $x_0\in\Omega$,  $R>0$ and $M>0$ such that $B_{2R}(x_0)\Subset\Omega$ and 
$M\ge\|\nabla u\|_{L^\infty(B_{2R}(x_0))}$. We set
\begin{equation*}
 \mathcal E_R=\frac1{R^2}\int_{B_{2R}(x_0)}
 \bigl(p^2+q^2+|a(p)|^2+|b(q)|^2\bigr)\dd x.
\end{equation*}
If $u$ is a locally Lipschitz solution of \eqref{eq:main} , for every $0<\rho<R$,
\begin{equation}\label{eq:quant}
 \osc_{B_\rho(x_0)}\nabla u
 \le\omega_{F,M}\!\left(\frac{96\mathcal E_R^{1/2}}{\sqrt{\log(R/\rho)}}\right)
 +\omega_{G,M}\!\left(\frac{96\mathcal E_R^{1/2}}{\sqrt{\log(R/\rho)}}\right)\,.
\end{equation}
Here,   $\osc_E\nabla u:=\osc_E \partial_1u+\osc_E \partial_2u$.
\end{corollary}

\begin{remark}
    The constant $96$ is probably not optimal.
\end{remark}

\begin{proof}
We use our smooth approximation on $B_{2R}(x_0)$ and  we apply Proposition~\ref{prop:smooth} to the intermediate disk $B_{3R/2}(x_0)$ the difference between the two radius is $R/2$:
\begin{equation*}
    \int_{B_\frac{3R}{2}}(|X_n|^2+|Y_n|^2)\dd x
 \le\frac{4C}{R^2}\int_{B_{2R}(x_0)}
 \bigl(p_n^2+q_n^2+|A_n|^2+|B_n|^2\bigr)\dd x\,.
\end{equation*}
Here, according to Proposition~\ref{prop:smooth}, we can take $C=12$.

We let $n\to\infty$, by
Lemma~\ref{lem:strong} the right-hand side converges to :
\begin{equation*}
    \frac{4C}{R^2}\int_{B_{2R}(x_0)}
 \bigl(p^2+q^2+|a(p)|^2+|b(q)|^2\bigr)\dd x= 4C \mathcal E_R\,.
\end{equation*}
 On the other hand, with Lemma \ref{lem:transbound} we obtain that the left-hand side is larger than
 \begin{equation*}
 \frac{1}{2}    \int_{B_{3R/2}(x_0)}(|\nabla f_n|^2+|\nabla g_n|^2)\dd x\,.
 \end{equation*}
 Since $(f_n)_{n\in\mathbb{N}}$ and $(g_n)_{n\in\mathbb{N}}$ are bounded in $W^{1,2}(B_{3R/2}(x_0))$, we can extract two subsequences from $\nabla f_n$ and $\nabla g_n$ converging weakly in $L^2(B_r)$. But thanks to Lemma \ref{lem:transbound}, $f_n\to T_F(p)$ and $g_n\to T_G(q)$ strongly in $L^2(B_R)$. Hence, their distributional derivatives converge to $\nabla T_F(p)$ and $\nabla T_G(q)$. By uniqueness of the limit, the weak $L^2$ limits are $\nabla T_F(p)$ and $\nabla T_G(q)$. The weak lower semicontinuity proves that:
\begin{equation*}
 \int_{B_R(x_0)}
 (|\nabla T_F(p)|^2+|\nabla T_G(q)|^2)\dd x
 \le 8C\mathcal E_R.
\end{equation*}
Since the smooth approximating transformations satisfy the maximum and minimum principles, it is also the case their locally uniform limits $T_F(p)$ and $T_G(q)$.
Therefore,
if we apply Lemma~\ref{lem:osc} we get that
\begin{equation*}
    \osc_{B_\rho(x_0)} T_F(p)
 +\osc_{B_\rho(x_0)}T_G(q)
 \le\frac{8C\mathcal E_R^{1/2}}{\sqrt{\log(R/\rho)}}
\end{equation*}
for any $0<\rho<R$.
The continuous representatives of $p,q$ take values in $[-M,M]$ on $B_R(x_0)$. Thus, we can use \eqref{eq:invmod} to their oscillations. This proves \eqref{eq:quant}.
\end{proof}

\appendix

\section{Fat Cantor sets and singular measures}

\subsection{Construction of a fat Cantor set}
For example, let us consider a countable basis of intervals in $J$, let us say : \[
\mathcal B=\{I_1,I_2,I_3,\ldots\}\,,
\]
where $I_k:=(a_k,b_k)$ with $a_k,b_k\in\mathbb{Q}$.

Hence, for every open subset $I$ of $J$, there exists $n\in\mathbb{N}$ such that $I_n\subset I $.
Therefore, it is enough to construct $E$ such that $|I_n\cap E|>0$ and $|I_n\cap E^c|>0$ for every $n\in\mathbb{N}.$

Let us consider $I_1$, choose two disjoint compact nowhere-dense subsets
\[
K_1,L_1\subset I_1
\]
such that $|K_1|>0$ and $|L_1|>0$, which can be obtained as Cantor set. Then, we suppose that we have constructed \[
K_1,L_1,\ldots,K_{n-1},L_{n-1}\,,\] where all the sets are pairwise disjoint, compact, nowhere-dense, and of postive measure. We set $F_{n-1}:=\bigcup_{j=1}^{n-1} (K_j\cup L_j)$. Then, since $F_{n-1}$ is nowhere dense, we can find a nonempty open interval in $I_n\backslash F_{n-1}$. We choose two open nonempty intervals $U_n,V_n\subset I_n\backslash F_{n-1}$. Inside $U_n$, we choose a compact nowhere-dense set \(K_n\) of positive measure, and in $V_n$ we choose a compact nowhere-dense set \(L_n\) of positive measure.
We can construct the remaining part of the sequence by induction.

We set 
\[
E=\bigcup_{n\in\mathbb{N}} K_n\,.
\]
Hence, $E$ is a measurable subset of $J$ such that \eqref{eq:thick} is satisfied :
\begin{equation*}
     |E\cap I|>0,\qquad |I\setminus E|>0
 \qquad\text{for every nonempty open }I\subset J\,.
\end{equation*}

\subsection{Singular measures}

As before, we consider  a countable basis of intervals in $J$, let us say : \[
\mathcal B=\{I_1,I_2,I_3,\ldots\}\,.
\]
For each $n\in\mathbb{N}$, let us consider the middle-third Cantor set $C_n\subset I_n$. This set is compact and $|C_n|=0$. Then, we define $\nu_n$ as the Cantor probability measure over $C_n$, which is nonatomic. 
We set $\mu^s=\sum_{n\ge1}2^{-n}\nu_n$. The union of the supports is a Lebesgue-null set, therefore, the sum is singular, while every nonempty open subinterval of $J$ has positive measure.

\section*{Acknowledgments}
The author would like to thank Thibault Lacombe for fruitful discussions on this topic.

\section*{AI disclosure statement}
In this article, AI tools assisted the redaction and proof reading of the paper. However, the ideas and the mathematical work was carried out by the author, who takes full responsibility for the contents of this paper.

\end{document}